\documentclass[11pt,a4paper]{article}

\usepackage[authoryear,longnamesfirst]{natbib}
\usepackage{geometry}
\usepackage[colorlinks=true,linkcolor=blue,citecolor=blue,urlcolor=blue]{hyperref}
\usepackage{amsmath,amssymb,amsthm,mathtools}
\numberwithin{equation}{section}
\usepackage{enumitem}
\usepackage{xcolor}

\theoremstyle{definition}

\theoremstyle{remark}

\newcommand{\itemhead}[1]{\par\noindent\textbf{#1}\quad}
\newcommand{\pr}[1][Proof]{\par\noindent\textbf{#1}.\quad}
\newcommand{\proofdone}{\hfill\ensuremath{\square}\par}
\newcommand{\Des}{\operatorname{Des}}
\newcommand{\IDes}{\operatorname{IDes}}
\newcommand{\maj}{\operatorname{maj}}
\newcommand{\rev}{\operatorname{rev}}
\newcommand{\MM}{\mathcal M}
\newcommand{\AAc}{\mathcal A}
\newcommand{\JJ}{\mathcal J}
\newcommand{\RR}{\mathcal R}

\allowdisplaybreaks[2]
\setlist{nosep,leftmargin=2em}

\begin{document}

	\title{Descent-set refinements of two major-index conjectures}
	\author{Ziyi Yang\\
	School of Mathematical Sciences, Hebei Normal University\\
	Shijiazhuang 050024, China\\
	\texttt{yangziyi.2000@outlook.com}
	\and
	Feng Zhao\\
	School of Mathematical Sciences, Hebei Normal University\\
	Shijiazhuang 050024, China\\
	\texttt{zhaofeng@hebtu.edu.cn}}
	\date{}

	\begin{abstract}
		We prove the equivalence assertion in the conjecture of Dokos et al. on major-index Wilf equivalence for a two-parameter family of pattern pairs. In fact, the corresponding avoidance classes have the same joint distribution of descent sets and inverse descent sets, with the latter reflected. This also gives a descent-set refinement of Dahlberg's major-index reciprocity for permutations. Applying the same construction to symmetric matrix fillings gives the corresponding refinement for involutions. The key step is to identify parts of a filling that can be modified while retaining enough information to recover the original filling.
	\end{abstract}
\maketitle
	
	\section{Introduction}
	
	Wilf-equivalent patterns need not have the same major-index distribution on their avoidance classes. Following Sagan and Savage~\citeyearpar[Section~6.2]{sagan-savage}, one can ask which Wilf equivalences survive after imposing a permutation statistic. For the major index, Dokos et al.~\citeyearpar{dokos} conjectured an infinite family of such equivalences. We prove these equivalences at the level of descent sets and also determine how the inverse descent sets are matched.
	
	Let $S_n$ be the set of permutations of $[n]=\{1,\ldots,n\}$.
	For $\pi=\pi_1\cdots\pi_n\in S_n$, define its reversal,
	complement, and reverse-complement by
	\[
	\pi^r=\pi_n\cdots\pi_1,\qquad
	\pi^c=(n+1-\pi_1)\cdots(n+1-\pi_n),\qquad
	\pi^{rc}=(n+1-\pi_n)\cdots(n+1-\pi_1).
	\]
	Write
	\[
	\Des(\pi)=\{i\in[n-1]:\pi_i>\pi_{i+1}\},\qquad
	\IDes(\pi)=\Des(\pi^{-1}).
	\]
	We say that $\pi$ contains $\tau$ if some subsequence of $\pi$
	standardizes to $\tau$; otherwise $\pi$ avoids $\tau$. Let $S_n(\tau)$ be the avoidance class of $\tau$, and put
	\[
	\maj(\pi)=\sum_{i\in\Des(\pi)}i,\qquad
	M_n(\tau;t)=\sum_{\pi\in S_n(\tau)}t^{\maj(\pi)}.
	\]
	If $M_n(\sigma;t)=M_n(\tau;t)$ for every $n$, then $\sigma$ and $\tau$ are said to be major-index Wilf-equivalent.
	
	Let $\iota_j=12\cdots j$ and $\delta_j=j\cdots21$, and let $\oplus$ and $\ominus$ denote direct and skew sums. For $p\ge1$ and $q\ge2$, define
	\[
	\begin{aligned}
		A_{p,q}&=\iota_p\oplus\delta_q=12\cdots p\,(p+q)(p+q-1)\cdots(p+1),\\
		B_{p,q}&=\iota_{p+1}\ominus\delta_{q-1}=q(q+1)\cdots(p+q)(q-1)\cdots1.
	\end{aligned}
	\]
	Dokos et al.~\citeyearpar[Conjecture~2.7]{dokos} conjectured that \(A_{p,q}\) and \(B_{p,q}\) are major-index Wilf-equivalent. Yan, Ge, and Zhang~\citeyearpar[Theorems~1.4 and~1.5]{yan} proved the case \(q=2\) by constructing descent-set-preserving bijections. Reversal gives the case \(p=1\), since \(A_{p,q}^{r}=B_{q-1,p+1}\) and \(\operatorname{Des}(\pi^{r})=[n-1]\setminus(n-\operatorname{Des}(\pi))\), where \(n-S=\{n-s:s\in S\}\). The first case not covered by these results is \((p,q)=(2,3)\), the pair \(12543,34521\). The following theorem settles the remaining cases \(p\ge2\) and \(q\ge3\), and gives a joint refinement for the entire family: the descent set is unchanged, while the inverse descent set is reflected.
	
	\itemhead{Theorem 1.1.} For $p\ge1$, $q\ge2$, $n\ge1$, and $D,S\subseteq[n-1]$, we have
	\begin{equation}
		\begin{split}
			&\#\{\pi\in S_n(A_{p,q}):\Des(\pi)=D,\ \IDes(\pi)=S\}\\
			&\qquad=\#\{\pi\in S_n(B_{p,q}):\Des(\pi)=D,\ \IDes(\pi)=n-S\},
		\end{split}\label{eq:1:1}
	\end{equation}
	where $n-S=\{n-s:s\in S\}$.
	
	Summing \eqref{eq:1:1} over \(S\) gives the descent-set equidistribution and hence the claimed major-index Wilf equivalence. For \(U=[n-1]\), value complementation satisfies
	\[
	\operatorname{Des}(\pi^c)=U\setminus\operatorname{Des}(\pi),
	\qquad
	\operatorname{IDes}(\pi^c)=n-(U\setminus\operatorname{IDes}(\pi)).
	\]
	Thus \eqref{eq:1:1} also holds for \(A_{p,q}^{c}\) and \(B_{p,q}^{c}\). This proves the equivalence assertion of Dokos et al.'s conjecture. We do not address its classification assertion.
	
	Set \(C_{p,q}=B_{p,q}^{c}=\delta_{p+1}\oplus\iota_{q-1}\). The same complementation formula, applied to the right-hand side of \eqref{eq:1:1} alone, matches \((D,S)\) for \(A_{p,q}\)-avoiders with \((U\setminus D,U\setminus S)\) for \(C_{p,q}\)-avoiders. This yields Dahlberg's major-index reciprocity for ordinary permutations~\citeyearpar[Conjecture~6.12]{dahlberg}.
	
	The unweighted equality for \(A_{p,q}\) and \(C_{p,q}\) follows from earlier prefix-exchange results. The reverse-complement of \(A_{p,q}\) is \(\delta_q\oplus\iota_p\). Replacing the decreasing prefix in this pattern or in \(C_{p,q}\) by an increasing prefix gives \(\iota_{p+q}\), so the result of Backelin, West, and Xin~\citeyearpar{bwx2007} applies. The involution version of Bousquet-M\'elou and Steingr\'imsson~\citeyearpar{bms2005} gives the same unweighted equality for involutions, since reverse-complement preserves involutions.
	
	The distribution identity for ordinary permutations does not by itself give the corresponding identity for involutions. Our matrix construction also works on symmetric fillings, which gives a descent-set refinement of Dahlberg's involution conjecture~\citeyearpar[Conjecture~6.13]{dahlberg}. Let \(I_n(\tau)\) denote the set of \(\tau\)-avoiding involutions. For the next theorem we also allow \(p=0\), using \(A_{0,q}=\delta_q\) and \(C_{0,q}=\iota_q\).
	
	\itemhead{Theorem 1.2.} For $p\ge0$, $q\ge2$, $n\ge1$, and $D\subseteq[n-1]$, we have
	\begin{equation}
		\#\{\pi\in I_n(A_{p,q}):\Des(\pi)=D\}
		=\#\{\pi\in I_n(C_{p,q}):\Des(\pi)=[n-1]\setminus D\}.
		\label{eq:1:2}
	\end{equation}
	
	The parameters \(k\) and \(m\) in Dahlberg's conjectures are \(p\) and \(p+q\), respectively. Weighting each descent set by the corresponding power of \(t\) gives the reciprocity in \eqref{eq:4:4}. The case \(p=0\) follows classically by transposing the Robinson--Schensted tableaux; interchanging the two monotone patterns also gives the endpoint \(q=1\) of the reciprocity. The pair \(132,213\), corresponding to \(p=1\) and \(q=2\), was treated by Dahlberg~\citeyearpar[Theorem~6.9]{dahlberg}.
	
	Section~2 encodes the two descent-set conditions by block-count matrices, using the classical correspondence underlying Foulkes's enumeration~\citeyearpar{foulkes}. A forbidden occurrence then requires one chain in the part of the matrix determined by another chain. Krattenthaler's correspondence~\citeyearpar{kratt} exchanges chain-length bounds on a fixed Ferrers region, but here the regions depend on the filling. In Section~3 we show how to recover each region after refilling: in the first step from truncated chain lengths, and in the second from witness chains outside the region. Both steps preserve symmetry. Section~4 uses subset inversion to pass from descent-set containment to exact distributions.

	\section{Matrices and descent conditions}
	
	\itemhead{Definition 2.1.} Let $\alpha=(\alpha_1,\ldots,\alpha_a)$ and $\beta=(\beta_1,\ldots,\beta_b)$ be two compositions of $n$, defining consecutive position blocks and value blocks, respectively, with block boundaries denoted by
	\[
	S(\alpha)=\{\alpha_1,\alpha_1+\alpha_2,\ldots,\alpha_1+\cdots+\alpha_{a-1}\},
	\]
	and similarly for $S(\beta)$. Rows correspond to consecutive position blocks and columns to consecutive value blocks. Let $\MM(\alpha,\beta)$ be the set of all $a\times b$ nonnegative integer matrices with row sums $\alpha$ and column sums $\beta$. The entry $M_{ij}$ records the number of entries of the permutation whose position lies in block $i$ and whose value lies in block $j$.
	
	\itemhead{Example 2.2.} Take $\alpha=\beta=(1,2,2)$ and $n=5$. The position blocks and value blocks are both $\{1\},\{2,3\},\{4,5\}$. For the permutation $21435$, the three position blocks are $2\mid1,4\mid3,5$, and counting block by block gives
	\[
	M=\begin{pmatrix}0&1&0\\1&0&1\\0&1&1\end{pmatrix}.
	\]
	The matrix records only the number of entries in each pair of blocks. It does not record the specific values or their order within the blocks. For example, the permutation $31425$ gives the same matrix. Therefore, to recover a permutation uniquely from the matrix, we introduce the increasing encoding $E_+$ and the decreasing encoding $E_-$.
	
	$E_+$ distributes the values in each value block to the rows in increasing order, and lists each position block increasingly. For the matrix $M$ in Example 2.2, value $1$ goes to row block $2$; values $2,3$ go respectively to row blocks $1,3$; values $4,5$ go respectively to row blocks $2,3$. Hence
	$E_+(M)=2\mid1,4\mid3,5=21435$.
	$E_-$ distributes each value block in decreasing order and lists each position block decreasingly. Here values $3,2$ go respectively to row blocks $1,3$; the value block $\{4,5\}$ is also distributed in decreasing order, with values $5,4$ going respectively to row blocks $2,3$. Hence $E_-(M)=3\mid5,1\mid4,2=35142$.
	
	\itemhead{Lemma 2.3.} Put $P=S(\alpha)$, $Q=S(\beta)$, and $U=[n-1]$. The readings $E_+$ and $E_-$ are bijections from $\MM(\alpha,\beta)$ onto their respective images, namely
	\[
	\begin{aligned}
		E_+(\MM(\alpha,\beta))&=\{\pi\in S_n:\Des(\pi)\subseteq P,\ \IDes(\pi)\subseteq Q\},\\
		E_-(\MM(\alpha,\beta))&=\{\pi\in S_n:\Des(\pi)\supseteq U\setminus P,\ \IDes(\pi)\supseteq U\setminus Q\}.
	\end{aligned}
	\]
	Moreover,
	\begin{equation}
		E_+(M^{\mathsf T})=E_+(M)^{-1},\qquad
		E_-(M^{\mathsf T})=E_-(M)^{-1}.
		\label{eq:2:1}
	\end{equation}
	Consequently, when $\alpha=\beta$, symmetric matrices correspond exactly to involutions in the two images.
	
	\pr
	First consider $E_+$. Given $M\in\MM(\alpha,\beta)$, process each value block $j$ as follows. Arrange its $\beta_j$ values in increasing order. Then assign them, in order, to position blocks $1,\ldots,a$, using $M_{1j},\ldots,M_{aj}$ values in the respective blocks. Finally, arrange the values in each position block increasingly. The column sums ensure that every value is assigned exactly once. The row sums ensure that each position block receives the required number of values. Thus, this procedure defines a permutation $\pi\in S_n$.
	
	We next verify the descent-set conditions. By construction, the entries in each position block are increasing. Hence, $\Des(\pi)\subseteq P$.
	
	Now let $\pi=E_+(M)$. Values in each value block are assigned to the position blocks in increasing order. Each position block is also read increasingly. Therefore, if $j\notin Q$, then $\pi^{-1}(j)<\pi^{-1}(j+1)$. It follows that $\IDes(\pi)\subseteq Q$.
	
	Conversely, suppose that $\pi\in S_n$ satisfies $\Des(\pi)\subseteq P$ and $\IDes(\pi)\subseteq Q$. Define $M=(M_{ij})$ by letting $M_{ij}$ count the entries in position block $i$ whose values lie in value block $j$. The $i$th row sum is $\alpha_i$, and the $j$th column sum is $\beta_j$. Thus, $M\in\MM(\alpha,\beta)$.
	
	We now show that the construction recovers $\pi$. Since $\Des(\pi)\subseteq P$, the entries in each position block are increasing. Also, since $\IDes(\pi)\subseteq Q$, we have
	\[
	\pi^{-1}(j)<\pi^{-1}(j+1)\qquad\text{for every }j\notin Q.
	\]
	Thus, the values in each value block appear in increasing order in $\pi$. The entry $M_{ij}$ records how many values from value block $j$ lie in position block $i$. Hence, these values must be assigned to the position blocks in order, with exactly $M_{ij}$ values assigned to block $i$. Arranging the entries in each position block increasingly therefore recovers $\pi$. In particular, $E_+(M)=\pi$.
	
	Each entry of $M$ is uniquely determined by the corresponding position and value blocks of $\pi$. Hence, every permutation satisfying the two descent-set conditions corresponds to a unique matrix in $\MM(\alpha,\beta)$. This proves that $E_+$ is a bijection between the stated sets.
	
	For $E_-$, use decreasing order in both steps of the construction. The condition $\Des(\pi)\supseteq U\setminus P$ makes each position block decreasing. The condition $\IDes(\pi)\supseteq U\setminus Q$ makes the values in each value block appear in decreasing order. As above, these conditions determine the permutation uniquely from its matrix. This gives the inverse of $E_-$.
	
	Inversion interchanges positions and values. Thus, the block-count matrix of $\pi^{-1}$ is $M^{\mathsf T}$, and the compositions change from $(\alpha,\beta)$ to $(\beta,\alpha)$. Inversion also interchanges $\Des$ and $\IDes$. Hence, after exchanging the two compositions, $\pi^{-1}$ satisfies the corresponding reading conditions. The uniqueness proved above gives the identities in \textup{\eqref{eq:2:1}}.
	
	When $\alpha=\beta$ and $M=M^{\mathsf T}$, identity \eqref{eq:2:1} gives $E_+(M)=E_+(M)^{-1}$. Thus, $E_+(M)$ is an involution. Conversely, if $E_+(M)$ is an involution, then $E_+(M)=E_+(M^{\mathsf T})$. Since $E_+$ is injective, we obtain $M=M^{\mathsf T}$. The same argument applies to $E_-$. \proofdone
	
	Lemma 2.3 completes the translation of descent-set conditions into matrix conditions. We now express pattern avoidance in terms of chains in the matrices.
	
	\itemhead{Definition 2.4.} Let $M\in\MM(\alpha,\beta)$. View each cell $(i,j)$ as containing $M_{ij}$ individually selectable units; the same unit cannot be selected twice. The length of a chain is the number of its units. In the following four kinds of chains, every pair of adjacent units $(i,j),(i',j')$ satisfies the corresponding condition:
	\begin{itemize}
		\item weakly increasing chain: $i\le i'$ and $j\le j'$;
		\item weakly decreasing chain: $i\le i'$ and $j\ge j'$;
		\item strictly increasing chain: $i<i'$ and $j<j'$;
		\item strictly decreasing chain: $i<i'$ and $j>j'$.
	\end{itemize}
	
	\itemhead{Example 2.5.} Consider the matrix
	\[
	M=\begin{pmatrix}1&0&2&2\\0&1&0&1\\1&0&0&1\end{pmatrix}.
	\]
	The sequence $(1,1)\to(1,3)\to(1,3)\to(1,4)\to(1,4)$ is a weakly increasing chain of length $5$;
	$(1,4)\to(2,4)\to(3,1)$ is a weakly decreasing chain of length $3$;
	$(1,1)\to(2,2)\to(3,4)$ is a strictly increasing chain of length $3$;
	$(1,4)\to(2,2)\to(3,1)$ is a strictly decreasing chain of length $3$.
	
	We encode patterns as combinations of chains. The configuration $\AAc$ corresponds to $A_{p,q}$, $\RR$ corresponds to $B_{p,q}$ and $C_{p,q}$, and $\JJ$ is an intermediate configuration.
	
	\itemhead{Definition 2.6.} Fix $p\ge0$ and $q\ge2$. For units $x=(i,j)$ and $y=(i',j')$, write $x\preceq y$ for $i\le i'$ and $j\le j'$, and write $x\prec y$ for $i<i'$ and $j<j'$. Each of the following three configurations consists of a prefix and a suffix:
	\begin{itemize}
		\item $\AAc_{p,q}$: the prefix is a weakly increasing $p$-chain, the suffix is a strictly decreasing $q$-chain, and every prefix unit $x$ and every suffix unit $y$ satisfy $x\preceq y$;
		\item $\JJ_{p,q}$: the prefix is a weakly increasing $(p+1)$-chain, the suffix is a strictly increasing $(q-1)$-chain, and every prefix unit $x$ and every suffix unit $y$ satisfy $x\prec y$;
		\item $\RR_{p,q}$: the prefix is a weakly decreasing $(p+1)$-chain, the suffix is a strictly increasing $(q-1)$-chain, and every prefix unit $x$ and every suffix unit $y$ satisfy $x\prec y$.
	\end{itemize}
	When $p=0$, only the prefix of $\AAc_{p,q}$ is empty. Let $\rho$ denote column reflection, which reverses the column order of a matrix and leaves the rows unchanged.
	
	\itemhead{Remark 2.7.} Matrix row and column indices increase downward and to the right, respectively. Below, the smallest rectangle containing all cells of a chain is called its bounding rectangle; for example, the upper-left corner of a decreasing chain consists of the minimum row and minimum column, and need not be a cell of the chain.
	
	\itemhead{Lemma 2.8.} For the three patterns introduced in Section 1,
	\begin{equation}
		\begin{aligned}
			E_+(M)\text{ avoids }A_{p,q}&\Longleftrightarrow M\text{ avoids }\AAc_{p,q},\\
			E_+(\rho M)\text{ avoids }B_{p,q}&\Longleftrightarrow M\text{ avoids }\RR_{p,q},\\
			E_-(M)\text{ avoids }C_{p,q}&\Longleftrightarrow M\text{ avoids }\RR_{p,q}.
		\end{aligned}\label{eq:2:2}
	\end{equation}
	
	\pr
	Under the $E_+$ reading, entries in each position block increase. Entries from each value block also appear in increasing order. Thus, increasing subsequences correspond to weakly increasing chains, while decreasing subsequences correspond to strictly decreasing chains. A weakly increasing chain may use several units from the same cell. In this case, we select the required units in their reading order. Under $E_-$, decreasing and increasing subsequences correspond to weakly decreasing and strictly increasing chains, respectively.~Every value in an earlier column is smaller than every value in a later column. Within a column, the values appear in increasing order under \(E_+\) and in decreasing order under \(E_-\).
	
	An occurrence of $A_{p,q}$ gives an $\AAc_{p,q}$-configuration. For the converse, we need only consider cases in which the prefix and suffix share a row or a column. Suppose that a prefix unit lies in the same row as the first suffix unit. Its column is at most the column of the last suffix unit. Since the suffix is strictly decreasing and $q\ge2$, this column is smaller than the column of the first suffix unit. Thus, the prefix unit is read earlier in that row. Now suppose that a prefix unit lies in the same column as the last suffix unit. Its row is at most the row of the first suffix unit, which is strictly smaller than the row of the last suffix unit. Within a value block, units in earlier rows receive smaller values. Thus, the prefix unit is smaller than the last suffix unit. These observations show that every prefix unit is read before, and has smaller value than, every suffix unit.
	
	The pattern $C_{p,q}=\delta_{p+1}\oplus\iota_{q-1}$ has a decreasing prefix and an increasing suffix. Every value in the prefix is smaller than every value in the suffix. Under $E_-$, entries in each row decrease, and entries from each column also appear in decreasing order. Hence, a prefix-suffix pair in which the prefix value is smaller must have strictly increasing row and column coordinates. Conversely, strict increase in both coordinates guarantees that the positions and values both increase. Thus, an occurrence of $C_{p,q}$ corresponds exactly to an $\RR_{p,q}$-configuration.
	
	Finally, column reflection changes the column margins to $\rev\beta$. The increasing reading with these margins, followed by value complementation, changes both the distribution within each value block and the order within each position block to decreasing. In other words,
	\[
	E_-(M)=\bigl(E_+(\rho M)\bigr)^c.
	\]
	Therefore the second equivalence follows from the third together with $B_{p,q}^c=C_{p,q}$. \proofdone

	\section{A matrix bijection preserving row and column sums}
	
	We transform $\AAc$-avoiding fillings into $\RR$-avoiding fillings in two steps:
	\[
	\AAc\text{-avoiding}\ \xrightarrow{\ \Phi\ }\ \JJ\text{-avoiding}\
	\xrightarrow{\ \Psi\ }\ \RR\text{-avoiding}.
	\]
	The first step exchanges the strict-chain conditions. The second exchanges the weak-chain conditions. We begin with the Ferrers filling correspondence used in both steps.
	
	We use Krattenthaler's Ferrers filling correspondence $\kappa$ \citeyearpar[Theorem 13 and (4.5)]{kratt}. Our coordinates differ from the French coordinates used in the literature. For a northwest-closed Ferrers region, we obtain the French convention by reversing the direction in which the rows are drawn. For a southeast-closed region, we rotate the region by $180^\circ$, apply the correspondence, and rotate it back. These changes preserve the four types of chains.
	
	Throughout the discussion below, a chain in a region is required to have its bounding rectangle contained in that region. The map $\kappa$ preserves all row sums and column sums. It also sends the maximum length of a weakly increasing chain to the maximum length of a weakly decreasing chain. Similarly, it sends the maximum length of a strictly decreasing chain to the maximum length of a strictly increasing chain. We use these length correspondences only; we do not require a chain-by-chain correspondence. If the region is invariant under transposition, $\kappa$ restricts to a bijection on symmetric fillings \citeyearpar[Theorem 15 and (5.5)]{kratt}. In the growth diagram, row and column sums are given by absolute differences between the sizes of adjacent boundary partitions. Conjugating the boundary partitions does not change these differences. Thus, the correspondence used here preserves the margins. We take the identity map on an empty region or on a zero filling.
	
	For example, take the two $2\times2$ fillings with row and column sums both $(1,2)$:
	\[
	A=\begin{pmatrix}1&0\\0&2\end{pmatrix},\qquad
	B=\begin{pmatrix}0&1\\1&1\end{pmatrix}.
	\]
	$A$ contains a strictly increasing $2$-chain but no strictly decreasing $2$-chain. The reverse is true for $B$. These are the only two fillings with the given margins. The strict-chain length correspondence therefore gives $\kappa(A)=B$ and $\kappa(B)=A$.
	
	\subsection{Truncating weak chains and recovering the fixed part}
	
	\itemhead{Definition 3.1.} For $M\in\MM(\alpha,\beta)$, compute cell by cell starting from the upper-left corner
	\[
	H_{ij}=\max\{L_{i-1,j},L_{i,j-1}\},\qquad
	L_{ij}=M_{ij}+H_{ij},\qquad L_{0j}=L_{i0}=0.
	\]
	$L_{ij}$ is the maximum length of a weakly increasing chain in the rectangle $[1,i]\times[1,j]$. Remove the units in cell $(i,j)$ from any such chain. The remaining units lie in one of the two predecessor rectangles, to the left or above. Conversely, a chain in either predecessor rectangle can be extended by all units in cell $(i,j)$. This gives the stated recurrence.
	
	Number the $M_{ij}$ units in cell $(i,j)$ by $H_{ij}+1,\ldots,H_{ij}+M_{ij}$. Retain the units whose labels are at most $p$, and set
	\[
	G_{ij}=\min\{M_{ij},(p-H_{ij})_+\},\qquad W=M-G,\qquad
	\Omega=\{(i,j):L_{ij}\ge p\},
	\]
	where $(x)_+=\max\{x,0\}$. The region $\Omega$ is closed under increasing either coordinate, and $W$ vanishes outside $\Omega$. A cell may contain both fixed and movable units; this is precisely why we truncate at the level of units rather than entire cells.
	
	Define $\Phi(M)=G+\kappa_\Omega(W|_\Omega)$, and extend the refilled part by zero outside $\Omega$. Thus, $G$ remains fixed and only $W$ changes. The next example illustrates the map and its inverse. The truncation is based on Stanley's transfer map \citeyearpar{stanley}.
	
	\itemhead{Example 3.2.} Take $p=q=2$, $\alpha=\beta=(1,2,2)$, and take
	\[
	M=\begin{pmatrix}1&0&0\\0&1&1\\0&1&1\end{pmatrix},
	\]
	which contains $\AAc_{2,2}$. The prefix $(1,1),(2,2)$ is weakly increasing, the suffix $(2,3),(3,2)$ is strictly decreasing, and every prefix unit is $\preceq$ every suffix unit. Compute cell by cell using $L_{ij}=M_{ij}+\max\{L_{i-1,j},L_{i,j-1}\}$; for example,
	\[
	L_{22}=1+\max(L_{12},L_{21})=2,\qquad
	L_{23}=1+\max(L_{13},L_{22})=3.
	\]
	Computing the other cells in the same way gives
	\[
	L=\begin{pmatrix}1&1&1\\1&2&3\\1&3&4\end{pmatrix},\qquad
	H=\begin{pmatrix}0&1&1\\1&1&2\\1&2&3\end{pmatrix}.
	\]
	From $G_{ij}=\min\{M_{ij},(2-H_{ij})_+\}$, for example,
	\[
	G_{11}=\min\{1,2\}=1,\qquad
	G_{22}=\min\{1,1\}=1,\qquad
	G_{23}=G_{33}=0.
	\]
	Hence
	\[
	G=\begin{pmatrix}1&0&0\\0&1&0\\0&0&0\end{pmatrix},\qquad
	W=M-G=\begin{pmatrix}0&0&0\\0&0&1\\0&1&1\end{pmatrix}.
	\]
	The region is $\Omega=\{L_{ij}\ge2\}=\{(2,2),(2,3),(3,2),(3,3)\}$, and
	$W|_\Omega=\left(\begin{smallmatrix}0&1\\1&1\end{smallmatrix}\right)$.
	$\kappa_\Omega$ preserves row and column sums $(1,2)$ inside $\Omega$. The chain-length correspondence and the prescribed margins give
	\[
	\kappa_\Omega(W|_\Omega)=\begin{pmatrix}1&0\\0&2\end{pmatrix},
	\qquad
	\Phi(M)=G+\kappa_\Omega(W|_\Omega)=\begin{pmatrix}1&0&0\\0&2&0\\0&0&2\end{pmatrix}.
	\]
	This output contains $\JJ_{2,2}$: its weakly increasing prefix uses one unit of cell $(1,1)$ and two distinct units of cell $(2,2)$, and its suffix uses one unit of cell $(3,3)$. Cell $(2,2)$ simultaneously contains one originally fixed unit and one unit obtained from refilling. Recomputing the chain lengths of $\Phi(M)$ and truncating them at $2$ gives
	\[
	T=\begin{pmatrix}1&1&1\\1&2&2\\1&2&2\end{pmatrix},
	\]
	so Theorem 3.5 recovers the original $G$. Subtracting $G$ and applying the inverse chain correspondence in $\Omega$ recovers $W$, and hence $M$.
	
	We first establish two lemmas that will be used
	to prove the bijectivity of the refilling map.
	
	\itemhead{Lemma 3.3.} For $M\in\MM(\alpha,\beta)$, $M$ contains $\AAc$ if and only if $W|_\Omega$ contains a strictly decreasing $q$-chain whose bounding rectangle lies in $\Omega$.
	
	\pr
	Let $y_1,\ldots,y_q$ be a strictly decreasing $q$-chain, and let
	$c=(i_{y_1},j_{y_q})$
	be the upper-left corner of its bounding rectangle. A unit $x$ satisfies $x\preceq y_s$ for every $s$ if and only if $x\preceq c$. Thus, this suffix can be extended to an $\AAc$-configuration in $M$ if and only if $L_c\ge p$. Since $q\ge2$, every suffix cell has at least one coordinate larger than the corresponding coordinate of $c$. Therefore, the prefix and suffix cannot share a unit.
	
	If $L_c\ge p$, then $c\in\Omega$. Since $\Omega$ is southeast-closed, the entire bounding rectangle lies in $\Omega$. For each $y_s$, at least one predecessor rectangle contains $c$. Hence $H_{y_s}\ge L_c\ge p$, so $G_{y_s}=0$. Thus, all units of the suffix remain in $W$.
	
	Conversely, suppose that $W|_\Omega$ contains a strictly decreasing $q$-chain whose bounding rectangle lies in $\Omega$. Let $c$ be the upper-left corner of this rectangle. Since $c\in\Omega$, the matrix $M$ contains a weakly increasing $p$-chain in the upper-left rectangle of $c$. This chain, together with the given suffix, forms an $\AAc$-configuration. If $p=0$, we take the prefix to be empty. \proofdone
	
	\itemhead{Lemma 3.4.} For $M\in\MM(\alpha,\beta)$, $M$ contains $\JJ$ if and only if $W|_\Omega$ contains a strictly increasing $q$-chain.
	
	\pr
	Suppose first that $M$ contains $\JJ$. Move the last unit $v$ of the weakly increasing $(p+1)$-chain to the beginning of the strictly increasing $(q-1)$-chain. We obtain
	\[
	\underbrace{u_1\cdots u_p}_{\text{weakly increasing $p$-chain}}\ \
	\underbrace{v\,w_1\cdots w_{q-1}}_{\text{strictly increasing $q$-chain}}.
	\]
	The first $p+1$ units lie in the upper-left rectangle of $v$. Thus $L_v\ge p+1$, and consequently
	\[
	W_v=M_v-\min\{M_v,(p-H_v)_+\}>0.
	\]
	If some prefix units lie in the same cell as $v$, the condition $W_v>0$ is still sufficient. For each $w_s$, we have $v\prec w_s$. Hence $H_{w_s}\ge L_v>p$, so $W_{w_s}=M_{w_s}>0$. The upper-left corner of the bounding rectangle of this strictly increasing chain is $v$. Since $v\in\Omega$, the entire rectangle lies in $\Omega$.
	
	Conversely, suppose that $W|_\Omega$ contains a strictly increasing chain $v,w_1,\ldots,w_{q-1}$. Since $W_v>0$, we have $M_v>0$ and $L_v>p$. Choose a weakly increasing chain of length $L_v$ in the upper-left rectangle of $v$. By the recurrence, we may place all units of cell $v$ at the end of this chain. Take the first $p$ units and the final unit. They form a weakly increasing chain of length $p+1$, with no unit repeated. Each of these units satisfies $x\preceq v\prec w_s$. Together with $w_1,\ldots,w_{q-1}$, they form a $\JJ$-configuration. \proofdone

	\itemhead{Theorem 3.5.} The map
	\[
	\Phi:\{M\in\MM(\alpha,\beta):M\text{ avoids }\AAc\}
	\longrightarrow
	\{M\in\MM(\alpha,\beta):M\text{ avoids }\JJ\}
	\]
	is a bijection preserving row and column sums. When $\alpha=\beta$, it restricts to a bijection between the symmetric fillings in these two classes.
	
	\pr
	We divide the proof into three steps. First, we show that the truncated longest-chain array determines the fixed part and the refilling region uniquely. We also show that these data do not change when we refill the region with any nonnegative filling. Next, we construct the inverse map. Finally, we verify that the map preserves symmetry.
	
	\medskip
	\noindent\textbf{Step 1: Recovering the fixed part and the refilling region.}
	
	Let
	\[
	T_{ij}=\min\{p,L_{ij}\}.
	\]
	By Definition 3.1, we have
	\[
	\begin{aligned}
		G_{ij}
		&=\min\{M_{ij},(p-H_{ij})_+\}\\
		&=\min\{p,H_{ij}+M_{ij}\}-\min\{p,H_{ij}\}\\
		&=T_{ij}-\max\{T_{i-1,j},T_{i,j-1}\}.
	\end{aligned}
	\]
	This identity follows from $L_{ij}=H_{ij}+M_{ij}$ and
	$H_{ij}=\max\{L_{i-1,j},L_{i,j-1}\}$.

	Conversely, the identity above, together with the boundary conditions
	$T_{0j}=T_{i0}=0$, shows that the longest weakly increasing chain
	lengths in $G$ satisfy
	\[
	L_{ij}(G)
	=G_{ij}+\max\{L_{i-1,j}(G),L_{i,j-1}(G)\}
	=T_{ij}.
	\]
	The last equality follows by induction on $i+j$.
	Thus $T$ is precisely the array of longest weakly increasing chain
	lengths of $G$. In particular, $T$ uniquely determines both
	\[
	G_{ij}=T_{ij}-\max\{T_{i-1,j},T_{i,j-1}\}
	\qquad\text{and}\qquad
	\Omega=\{(i,j):T_{ij}=p\}.
	\]
	Hence the pair $(G,\Omega)$ can be uniquely recovered from $T$.
	
	\medskip
	\noindent\textbf{Step 2: Stability under refilling.}
	
	Let $W'$ be any nonnegative filling supported in $\Omega$, and put
	\[
	N=G+W'.
	\]
	We claim that
	\[
	\min\{p,L_{ij}(N)\}=T_{ij}
	\qquad\text{for all }(i,j).
	\]
	
	If $(i,j)\in\Omega$, then $L_{ij}(G)=T_{ij}=p$.
	Since $N\geq G$, we have $L_{ij}(N)\geq p$, and hence the displayed identity holds.
	
	If $(i,j)\notin\Omega$, the northwest rectangle
	$[1,i]\times[1,j]$ is disjoint from $\Omega$, since $\Omega$
	is closed under increasing either coordinate. Thus $N$ and $G$
	coincide throughout this rectangle, and consequently
	\[
	L_{ij}(N)=L_{ij}(G)=T_{ij}<p.
	\]
This proves the displayed identity in this case as well.
	
	Therefore, recomputing the truncated longest-chain array from $N$
	always recovers the original array $T$. By Step 1, the fixed part
	and the refilling region recovered from $N$ are still precisely
	$G$ and $\Omega$. This establishes the stability of the decomposition
	under refilling.
	
	If $M$ avoids $\AAc$, Lemma 3.3 rules out a strictly decreasing
	$q$-chain in $W|_\Omega$. Hence
	$\kappa_\Omega(W|_\Omega)$ has no strictly increasing $q$-chain.
By the stability established above, this is the movable
part of $\Phi(M)$. Hence Lemma 3.4 implies that
$\Phi(M)$ avoids $\JJ$.
	
	\medskip
	\noindent\textbf{Step 3: Constructing the inverse map and verifying
		bijectivity.}
	
	Given any $N\in\MM(\alpha,\beta)$ avoiding $\JJ$, compute
	\[
	T'_{ij}=\min\{p,L_{ij}(N)\},
	\]
	and define
	\[
	G'_{ij}
	=T'_{ij}-\max\{T'_{i-1,j},T'_{i,j-1}\},
	\qquad
	\Omega'=\{(i,j):T'_{ij}=p\}.
	\]
	By Step 1, $G'$ is exactly the fixed part obtained from $N$
	according to Definition 3.1. In particular, $N-G'$ is supported
	in $\Omega'$. We may therefore define
	\[
	\Phi^{-1}(N)
	=
	G'+\kappa_{\Omega'}^{-1}
	\bigl((N-G')|_{\Omega'}\bigr),
	\]
	where the refilled part is extended by zero outside $\Omega'$.
	
	We first show that $\Phi^{-1}(N)$ avoids $\AAc$. Since $N$ avoids
	$\JJ$, Lemma 3.4 implies that $(N-G')|_{\Omega'}$ has no strictly
	increasing $q$-chain. By the inverse chain-length correspondence,
	\[
	\kappa_{\Omega'}^{-1}
	\bigl((N-G')|_{\Omega'}\bigr)
	\]
	has no strictly decreasing $q$-chain. Thus, by Lemma 3.3 applied
	in reverse, $\Phi^{-1}(N)$ avoids $\AAc$.
	
	Moreover, since $\kappa_{\Omega'}^{-1}$ preserves every row sum
	and every column sum, $\Phi^{-1}(N)$ has the same row and column
	sums as $N$. Therefore, $\Phi^{-1}$ maps the target class into
	the source class.
	
	We now verify that the two maps are inverses. First, let $M$ be
	any filling in the source class, and write $M=G+W$. Put
	\[
	N=\Phi(M)=G+\kappa_\Omega(W|_\Omega).
	\]
	By Step 2, the decomposition of $N$ has the same fixed part $G$
	and the same region $\Omega$. Hence
	\[
	\begin{aligned}
		\Phi^{-1}(\Phi(M))
		&=G+\kappa_\Omega^{-1}
		\bigl((N-G)|_\Omega\bigr)\\
		&=G+\kappa_\Omega^{-1}
		\bigl(\kappa_\Omega(W|_\Omega)\bigr)\\
		&=G+W=M.
	\end{aligned}
	\]
	
	Conversely, let $N$ be any filling in the target class, and write
	$N=G'+W'$, where $W'=N-G'$ is supported in $\Omega'$.
	Set
	\[
	W''=\kappa_{\Omega'}^{-1}(W'|_{\Omega'}),
	\qquad
	M=\Phi^{-1}(N)=G'+W''.
	\]
	Since $W''$ is a nonnegative filling supported in $\Omega'$,
the stability result established in Step 2, applied to
$G'+W''$, gives
	\[
	\min\{p,L_{ij}(M)\}=T'_{ij}
	\qquad\text{for all }i,j.
	\]
	Thus, the decomposition of $M$ has the same fixed part $G'$
	and the same region $\Omega'$. Consequently,
	\[
	\begin{aligned}
		\Phi(\Phi^{-1}(N))
		&=G'+\kappa_{\Omega'}\bigl((M-G')|_{\Omega'}\bigr)\\
		&=G'+\kappa_{\Omega'}(W'')\\
		&=G'+W'=N.
	\end{aligned}
	\]
	Thus, $\Phi$ and $\Phi^{-1}$ are inverse maps. Therefore, $\Phi$
	is a bijection.
	
	The map $\kappa_\Omega$ preserves every row sum and column sum.
	The fixed part $G$ does not change. Hence, $\Phi$ preserves the
	row and column sums of the entire filling.
	
	Finally, suppose that $\alpha=\beta$ and $M=M^{\mathsf T}$.
	The recurrence for $L$ is invariant under transposition. Thus,
	$L$, $T$, $G$, and $W$ are symmetric, and so is $\Omega$.
	By the symmetric version of Krattenthaler's correspondence,
	$\kappa_\Omega$ maps symmetric fillings of $\Omega$ bijectively
	to symmetric fillings. Hence, $\Phi(M)$ is symmetric. The same
	argument applies to the inverse map. Therefore, $\Phi$ restricts
	to a bijection between the symmetric fillings in the two classes.
	\proofdone

	\subsection{Determining the refilling region by exterior chains}
	
	\itemhead{Definition 3.6.} For a matrix $N$, let $\Gamma$ consist of the cells $x$ for which the region strictly southeast of $x$ contains a strictly increasing $(q-1)$-chain. Define
	\[
	\Psi(N)=N|_{\Gamma^c}+\kappa_\Gamma(N|_\Gamma),
	\]
	where both parts are extended by zero outside their respective regions. The region $\Gamma$ is northwest-closed. Thus, this map keeps all units outside $\Gamma$ fixed. The use of chains outside the region as witnesses is related to the extension arguments of de Mier~\citeyearpar{demier} and Jel{\'i}nek and Mansour~\citeyearpar{jelinek}.
	
	\itemhead{Proposition 3.7.} The map
	\[
	\Psi:
	\{N\in\MM(\alpha,\beta):N\text{ avoids }\JJ\}
	\longrightarrow
	\{N\in\MM(\alpha,\beta):N\text{ avoids }\RR\}
	\]
	is a bijection preserving row and column sums. When $\alpha=\beta$, it restricts to a bijection between the symmetric fillings in these two classes.
	
	\pr
	Let $h=q-1$. Consider a weak chain, and let $z$ be the lower-right corner of its bounding rectangle. Thus, $z$ is the cell at the maximum row and maximum column of the rectangle. A strictly increasing $h$-chain lies strictly after all units of the weak chain if and only if $z\in\Gamma$. Since $\Gamma$ is northwest-closed, this is equivalent to requiring the entire bounding rectangle to lie in $\Gamma$. Hence
	\begin{equation}
		N\text{ contains }\JJ\Longleftrightarrow
		N|_\Gamma\text{ contains a weakly increasing }(p+1)\text{-chain},
		\label{eq:3:1}
	\end{equation}
	\begin{equation}
		N\text{ contains }\RR\Longleftrightarrow
		N|_\Gamma\text{ contains a weakly decreasing }(p+1)\text{-chain}.
		\label{eq:3:2}
	\end{equation}
	In both formulas, the bounding rectangle of the chain must lie in $\Gamma$. This condition is important for weakly decreasing chains. In that case, the corner $z$ need not be a unit of the chain. It is therefore not enough to require only that the chain's units lie in $\Gamma$.
	
	We next show that refilling does not change $\Gamma$. Suppose that $x\in\Gamma$. Choose a longest strictly increasing chain strictly southeast of $x$. Its last $h$ units must lie outside $\Gamma$. Indeed, if one of them belonged to $\Gamma$, there would be a strictly increasing chain of length $h$ after that unit. Replacing the remaining part of the original chain by this chain would produce a longer chain. Thus, the last $h$ units form a witness entirely outside $\Gamma$. This witness is unchanged by refilling.
	
	Conversely, suppose that $x\notin\Gamma$. No cell strictly southeast of $x$ can belong to $\Gamma$. Otherwise, the northwest-closedness of $\Gamma$ would imply $x\in\Gamma$. Hence, no cell strictly southeast of $x$ is refilled. No new witness can therefore appear. It follows that recomputing the region from $\Psi(N)$ gives the same set $\Gamma$.
	
	Thus, the same region $\Gamma$ can be used before and after refilling in \eqref{eq:3:1} and \eqref{eq:3:2}. The correspondence $\kappa_\Gamma$ exchanges the maximum lengths of weakly increasing and weakly decreasing chains. Therefore, $\Psi$ maps the $\JJ$-avoiding class to the $\RR$-avoiding class. It also preserves row and column sums. To invert the map, recompute $\Gamma$ from the output. Then apply $\kappa_\Gamma^{-1}$ inside $\Gamma$ and leave the exterior unchanged. This recovers the input. The same equivalences show that the inverse maps the $\RR$-avoiding class to the $\JJ$-avoiding class.
	
	If $N=N^{\mathsf T}$, transposition preserves strictly increasing chains. Thus, $\Gamma$ is symmetric. The map keeps the exterior fixed, and both $\kappa_\Gamma$ and its inverse preserve symmetry. Hence, $\Psi$ restricts to a bijection between symmetric fillings. \proofdone
	
	\itemhead{Corollary 3.8.} The composite map
	\[
	\mathcal T=\Psi\circ\Phi:
	\{M\in\MM(\alpha,\beta):M\text{ avoids }\AAc\}
	\longrightarrow
	\{M\in\MM(\alpha,\beta):M\text{ avoids }\RR\}
	\]
	is a bijection preserving row and column sums. When $\alpha=\beta$, it restricts to a bijection between the symmetric fillings in these two classes.
	
	\pr
	Theorem 3.5 and Proposition 3.7 establish the two bijections. Each preserves row and column sums and restricts to symmetric fillings. Their composite has the same properties. \proofdone

	\section{Proofs of the main theorems}
	
	With fixed margins, the matrix bijection gives containment conditions on descent sets. It does not directly give the exact descent set of each permutation. We use subset inversion to recover the exact distributions.
	
	\itemhead{Lemma 4.1.} Let $(a_{D,S})$ and $(b_{D,S})$ be two doubly indexed families, where $D,S$ range over subsets of $[n-1]$. If for all $P,Q\subseteq[n-1]$,
	\begin{equation}
		\sum_{D\subseteq P}\sum_{S\subseteq Q}a_{D,S}
		=\sum_{D\subseteq P}\sum_{S\subseteq Q}b_{D,S},
		\label{eq:4:1}
	\end{equation}
	then $a_{D,S}=b_{D,S}$ for all $D,S\subseteq[n-1]$.
	
	\pr
	Set $P=D$ and $Q=S$ in \eqref{eq:4:1}. Every term other than $(D,S)$ has $|D'|+|S'|<|D|+|S|$. Induction on $|D|+|S|$ therefore allows us to cancel all these terms on both sides. We obtain $a_{D,S}=b_{D,S}$. \proofdone
	
	\subsection{General permutations: reflected inverse descent sets}
	
	We are now ready to prove Theorem~1.1 by combining the results established in the preceding sections.
	
	\pr[Proof of Theorem 1.1]
	Fix $P,Q\subseteq[n-1]$. Let $\alpha$ and $\beta$ be the unique compositions such that $P=S(\alpha)$ and $Q=S(\beta)$. By Lemmas 2.3 and 2.8, $E_+$ gives a bijection from the $\AAc_{p,q}$-avoiding fillings in $\MM(\alpha,\beta)$ to
	\[
	\{\pi\in S_n(A_{p,q}):\Des(\pi)\subseteq P,\ \IDes(\pi)\subseteq Q\}.
	\]
	Similarly, $E_+\circ\rho$ gives a bijection from the $\RR_{p,q}$-avoiding fillings to
	\[
	\{\pi\in S_n(B_{p,q}):\Des(\pi)\subseteq P,\ \IDes(\pi)\subseteq n-Q\}.
	\]
	The set $n-Q$ arises from column reflection. The column sums of $\rho M$ are $\rev\beta$, and $S(\rev\beta)=n-S(\beta)$. Corollary 3.8 shows that the two sets have the same cardinality. Thus,
	\begin{equation}
		\begin{split}
			&\#\{\pi\in S_n(A_{p,q}):\Des(\pi)\subseteq P,\ \IDes(\pi)\subseteq Q\}\\
			&\qquad=\#\{\pi\in S_n(B_{p,q}):\Des(\pi)\subseteq P,\ \IDes(\pi)\subseteq n-Q\}
		\end{split}\label{eq:4:2}
	\end{equation}
	for all $P,Q$. Let $a_{D,S}$ be the exact distribution on the left, and set
	$b_{D,S}=\#\{\pi\in S_n(B_{p,q}):\Des(\pi)=D,\ n-\IDes(\pi)=S\}$.
	Group the terms on the two sides of \eqref{eq:4:2} according to $(\Des,\IDes)$ and $(\Des,n-\IDes)$, respectively. Note that $n-\IDes(\pi)\subseteq Q$ if and only if $\IDes(\pi)\subseteq n-Q$. Lemma 4.1 now gives $a_{D,S}=b_{D,S}$, which is \eqref{eq:1:1}. \proofdone
	
	\subsection{Involutions: complementary descent sets}
	
	We now turn to the proof of Theorem~1.2.
	
	\pr[Proof of Theorem 1.2]
	Take $\alpha=\beta$ and consider symmetric fillings. Put $P=S(\alpha)$ and $U=[n-1]$. By Lemma 2.3, $E_+$ maps these fillings bijectively to involutions with $\Des(\pi)\subseteq P$. Similarly, $E_-$ maps them bijectively to involutions with $\Des(\pi)\supseteq U\setminus P$. Since $\IDes(\pi)=\Des(\pi)$ for every involution, no additional condition on inverse descent sets is needed.
	By Lemma 2.8, $E_+(M)$ avoids $A_{p,q}$ exactly when $M$ avoids $\AAc_{p,q}$. Similarly, $E_-(M)$ avoids $C_{p,q}$ exactly when $M$ avoids $\RR_{p,q}$.
	We read the output of $\mathcal T$ directly using $E_-$. We do not apply column reflection, so the matrix remains symmetric.
	By the symmetric bijection in Corollary 3.8, we obtain
	\begin{equation}
		\#\{\pi\in I_n(A_{p,q}):\Des(\pi)\subseteq P\}
		=\#\{\pi\in I_n(C_{p,q}):U\setminus\Des(\pi)\subseteq P\}
		\label{eq:4:3}
	\end{equation}
	for all $P\subseteq U$. Group the terms on the two sides according to $\Des(\pi)$ and $U\setminus\Des(\pi)$, respectively. The one-index version of Lemma 4.1 then gives \eqref{eq:1:2}. \proofdone
	
	Multiply both sides of \eqref{eq:1:2} by $t^{\sum_{i\in D}i}$ and sum over all $D$. Since $\sum_{i\in U\setminus D}i=\binom n2-\sum_{i\in D}i$, we obtain Dahlberg's conjectured identity:
	\begin{equation}
		\sum_{\pi\in I_n(A_{p,q})} t^{\maj(\pi)}
		=t^{\binom n2}\sum_{\pi\in I_n(C_{p,q})}t^{-\maj(\pi)}.
		\label{eq:4:4}
	\end{equation}

	\section{Concluding remarks}
	A natural next step is to consider patterns formed from three monotone blocks. The difficulty is to identify a Ferrers region that detects the relevant chain condition and can still be recovered after refilling. The classification part of Dokos et al.'s conjecture, concerning other major-index Wilf-equivalences among patterns of length at least five, remains outside the scope of the present approach.
	
	\section*{Author contributions}
Ziyi Yang: Conceptualization, Formal analysis, Investigation, Methodology,
Writing -- original draft, Writing -- review and editing.
Feng Zhao: Conceptualization, Methodology, Supervision, Validation,
Project administration, Writing -- review and editing.

\section*{Funding}
	F. Zhao was partially supported by the National Natural Science Foundation of China under Grant No. 12671403 and by the Natural Science Foundation of Hebei Province under Grant No. A2026205045.
	
	\section*{Acknowledgments}
	The authors thank Yeong-Nan Yeh for his valuable guidance and helpful suggestions.
	\section*{Declaration of generative AI and
		AI-assisted technologies in the manuscript preparation process}
	
	During the preparation of this work, the authors used
	ChatGPT (OpenAI) to assist with language editing,
	mathematical exposition, and LaTeX formatting.
	The authors reviewed and edited the output as needed
	and take full responsibility for the content of the
	published article.
	
	\bibliographystyle{plainnat}
	\bibliography{dokos-cas-refs}
	
\end{document}